\documentclass[12pt]{amsart}
\usepackage[letterpaper,hmargin=1.12in,vmargin=1in]{geometry}
\usepackage{amsmath,amssymb,mathrsfs,tikz,float,needspace}
\usetikzlibrary{arrows.meta,calc,decorations.markings,decorations.pathreplacing}
\usepackage[hidelinks]{hyperref}
\newtheorem{theorem}{Theorem}
\newtheorem{lemma}{Lemma}
\newtheorem{corollary}{Corollary}
\newsavebox{\sharpbox}
\newdimen\sharpD
\newdimen\sharpH
\newdimen\sharpW
\newcommand{\extendsharp}[3]{\begingroup
  \setbox\sharpbox=\hbox{\mathsurround=0pt $#1\sharp$}%
  \sharpW=\wd\sharpbox \sharpH=\ht\sharpbox \sharpD=\dp\sharpbox
  \hbox{\rlap{\copy\sharpbox}\kern#2\sharpW\raise#3\sharpW\hbox{%
    \begin{pgfpicture}
      \pgfpathrectanglecorners{\pgfpoint{0pt}{-\sharpD}}{\pgfpoint{\sharpW}{\sharpH}}%
      \pgfusepath{use as bounding box}%
      \pgfpathrectanglecorners{\pgfpoint{.41\sharpW}{-2\sharpW}}{\pgfpoint{\sharpW}{3\sharpW}}%
      \pgfusepath{clip}%
      \pgftext[left,base]{\copy\sharpbox}%
      \pgfsetbaseline{0pt}%
    \end{pgfpicture}}}%
  \endgroup}
\newcommand{\longsharp}{\mathord{\mathchoice
  {\extendsharp\displaystyle{.425}{.124}}
  {\extendsharp\textstyle{.425}{.124}}
  {\extendsharp\scriptstyle{.425}{.137}}
  {\extendsharp\scriptscriptstyle{.38}{.122}}}}
\newcommand{\wrapped}[1]{#1^{\sharp}}
\newcommand{\fullywrapped}[1]{#1^{\longsharp}}
\newcommand{\bto}{\mathrel{\to_\beta}}
\newcommand{\bst}{\mathrel{\twoheadrightarrow_\beta}}
\newcommand{\FV}{\operatorname{FV}}
\newcommand{\obs}{\mathcal E}
\newcommand{\ZZ}{\mathbb Z}
\newcommand{\RR}{\mathbb R}
\title[A solution to the hyperrecurrence problem]{A Solution to the Hyperrecurrence Problem via~a~$\mathbb{Z}$-Cover}
\author{Ruslan Golov}

\hypersetup{pdftitle={A Solution to the Hyperrecurrence Problem via a ℤ-Cover},pdfauthor={Ruslan Golov}}
\begin{document}
\raggedbottom
\begin{abstract}
For every finite untyped $\lambda$-term $M$ there is a $\beta$-expansion $N$ with the same free variables such that $M$ does not reduce to $N$. Hence there are no hyper-recurrent $\lambda$-combinators. Morphisms of evaluation traces reduce the problem to bounding powers in a fixed point of a substitution. We use a $\ZZ$-cover of the shift suspension to exclude periodic orbits and then apply the repetition theorem of Ehrenfeucht and Rozenberg.
\end{abstract}
\maketitle

Statman's Problem 53 asks whether hyper-recurrent combinators exist. In the closed $\lambda$-calculus formulation \cite[\S6.1]{Satellite}, a closed term $M$ is hyper-recurrent if and only if any two closed terms $\beta$-convertible to $M$ are mutually reachable by $\beta$-reduction. Statman records a negative answer for $S,K$ combinatory logic \cite{Statman}. We work in the pure untyped $\lambda$-calculus modulo $\alpha$.

\begin{theorem}\label{thm:main}
For each finite term $M$ there is a finite term $N$ such that
\[
 \FV(N)=\FV(M),\qquad N\bst M,\qquad M\not\twoheadrightarrow_\beta N.
\]
\end{theorem}

If $M$ is closed, so is $N$. The pair $M,N$ therefore rules out hyper-recurrence in their conversion class. Iterating the theorem gives an infinite chain of strict expansions with the same free variables.

We use two expansions. The first wraps every syntax node in an erasing redex. If $M$ reduces to this expansion, the trace of $M$ is fixed by a substitution on addresses. The second expansion repeats a block of four addresses. We choose the number of repetitions so that a reduction to the second expansion would contradict the bound on powers in the fixed trace.

The $\ZZ$-cover of the shift suspension records changes in stack height between returns to the section. Sublinear displacement would force the lift of a periodic orbit to close. Such a lift cannot accommodate the arbitrarily large rises forced by the substitution. For Problem~53 the resulting bound on powers suffices. The same estimates show that the mean drift vanishes uniformly, yet no continuous choice of origin cancels the height increments (Corollary~\ref{cor:height}).

\section{Trace morphisms for \texorpdfstring{$\beta$}{β}-reductions}

A closure consists of a syntax occurrence and its environment of stored closures. We use a version of Krivine's call-by-name machine with open input and one binder per pop \cite{Krivine}. It starts with an empty environment and stack. At $MN$ it pushes the closure of $N$ in the current environment and enters $M$. At $\lambda x.M$ with a nonempty stack it pops the top closure, binds it to $x$ and enters the body. At a bound variable it enters the stored closure in its own environment. It halts at an unbound variable or at an abstraction with empty stack.

The alphabet of $M$ consists of its syntax addresses, including the root. At each step record the address of the current constructor, including every variable lookup. For a finite run append the address of the terminal constructor. Write $w(M)$ for the resulting word. Give application, abstraction and variable addresses weights $1,-1,0$ respectively and extend the weight $\delta_M$ additively to finite words. We omit the subscript when the alphabet is clear. From the initial empty stack, the weight of a prefix of steps equals the stack height. The terminal address records a visit but no step, even though a terminal abstraction has letter weight $-1$.

\begin{lemma}\label{lem:inv}
Every finite reduction path $M\bst N$ determines a nonerasing word morphism $h$ from the address alphabet of $N$ to words on that of $M$. It satisfies $\delta_M(h(e))=\delta_N(e)$ at every address $e$ of $N$. The runs both halt or both continue forever, and $w(M)=h(w(N))$.
\end{lemma}
\begin{proof}
Choose the object binders pairwise distinct and disjoint from the free object names. Reserve pairwise distinct free variables $s_e$ (one marker per address) and $\mathsf{end}$, all fresh for the object names. All auxiliary binders below are fresh. Define
\begin{align*}
 \obs(x_e)&=\lambda k.s_e(xk),\\
 \obs((\lambda x.M)_e)&=\lambda k.s_e(k(\lambda x.\obs(M))),\\
 \obs((MN)_e)&=\lambda k.s_e(\obs(M)(\lambda f.f\obs(N)k)).
\end{align*}
To encode a closure with code $P$ and environment $\rho$, simultaneously substitute in $\obs(P)$ the encodings of the closures stored in $\rho$ for the corresponding free object variables. Denote the result by $\obs_\rho(P)$. All substitutions avoid capture. The recursion is finite because an environment extension stores an already available closure. The empty stack is encoded by $\lambda v.\mathsf{end}$. If the rest of a stack has encoding $K$ and the top closure has encoding $D$, the whole stack has encoding $\lambda f.fDK$. A state is encoded by applying its closure encoding to its stack encoding.

Each nonterminal transition exposes $s_e$ and leaves the encoding of the next state in its argument. At an application, the new continuation contains the encoded operand and the old stack. At $\lambda x.M$ with top closure encoded by $D$, first rename the binder to keep it fresh for the substituted values. Let $\rho$ be the old environment with $x$ omitted. The computation after $s_e$ is
\[
 (\lambda f.fDK)(\lambda x.\obs_\rho(M))
 \bst \obs_\rho(M)[x:=D]\,K .
\]
This encodes the body in the extended environment with the remaining stack. At a bound variable with stored encoding $D$ the argument of $s_e$ is $DK$. At a terminal abstraction the empty continuation returns $\mathsf{end}$ after the last marker. At an unbound $x$ the residual is $xK$, even if arguments remain on the stack. In both cases the head is a free variable outside the marker alphabet. Iterating the calculations inside preceding markers therefore exposes any finite prefix, including the last address when the run halts.

Consider one contraction, using disjoint marker alphabets for source and target. Write the cut as $((\lambda x.B)_b A)_a\bto B[x:=A]$. Every target address has a source origin, using the origin in $A$ for an argument copy. Form $h(e)$ by listing, in order, the addresses $a,b$ if $e$ is the contractum root, the address of the replaced occurrence of $x$ if $e$ is the root of an argument copy, and the source origin of $e$. For example, when $B=x$ the contractum is a single copy of $A$. Entering its root in the source first makes the push and pop of the cut, then the lookup of $x$, and only then visits the root of $A$. The root image therefore has both insertions, in that order. At every address the added pair $ab$ and any added lookup contribute zero weight, and the source origin has the same constructor type as the target.

For a source word $u=e_1\cdots e_j$ write $s_u(Z):=s_{e_1}(\cdots s_{e_j}(Z)\cdots)$. In the target translation simultaneously replace each $s'_e$ by $\lambda z.s_{h(e)}(z)$ with fresh $z$. Contracting these marker applications puts the literal word $h(e)$ at each target constructor. We show that the source translation reduces to the same term. At the cut, the application clause passes $\obs(A)$ to the function encoded by the abstraction clause. In the argument of the two leading markers, the computation is
\[
   (\lambda f.f\obs(A)k)(\lambda x.\obs(B))
   \bst \obs(B)[x:=\obs(A)]\,k .
\]
The source translation of the cut therefore reduces to $\lambda k.s_a(s_b((\obs(B)[x:=\obs(A)])k))$.

With the two cut markers omitted, $\obs(B)[x:=\obs(A)]$ reduces to the translation of the contractum with the markers of replaced variables prefixed at the roots of the argument copies. At a replaced occurrence $x_e$ the expression is $\lambda k.s_e(\obs(A)k)$. Since $\obs(A)$ begins with a lambda, contracting its application to $k$ places $s_e$ immediately before the root marker of $A$. An unreplaced variable retains its marker. At an application the induction on $B$ applies to both translated children. At an abstraction it applies under a binder fresh for $A$. The induction covers erasure and multiple copies of the argument. The resulting translation begins with a lambda. Applying it to the outer $k$ places $s_a,s_b$ before its entire root word. Each surrounding constructor contains the translation of the hole as a subterm, so this common reduct gives convertibility in any context.

Apply both translations to the empty continuation $\lambda v.\mathsf{end}$. These are the encodings of the initial states, with the marker substitution on the target side. On the target side any finite observation can be replayed after marker substitution. Contracting the marker applications turns a prefix $u$ into the literal prefix $h(u)$. A free head marker and its position in a literal prefix survive every further reduction. Church--Rosser for open terms \cite[\S11.1]{Barendregt} gives the two observations a common reduct \cite[\S6, Theorem~16]{Pfenning}, so their words agree on the overlap.

At a halt the residual head also survives every reduction, including reductions inside the argument of $xK$. The other word cannot continue with another marker at that position. This excludes unequal finite lengths and a mixed pair, since an infinite word has arbitrarily long prefixes, as does its image under a nonerasing morphism. For two infinite runs, the first $j$ target letters expand to at least $j$ source letters, giving equality at every depth. This proves the one-step assertion. For steps $M_0\bto\cdots\bto M_r$ with reverse maps $h_1,\ldots,h_r$, substitution in these word equalities gives $h_1\circ\cdots\circ h_r$. The composite preserves weight and is nonerasing. The empty path uses the identity.
\end{proof}

\Needspace{11\baselineskip}
\section{The \texorpdfstring{$\ZZ$}{ℤ}-cover \texorpdfstring{$\tau$}{τ} and the topology of lifted orbits}

\begin{lemma}\label{lem:top}
Let $A$ be a finite alphabet with a weight $\delta:A\to\{-1,0,1\}$ extended additively to $A^*$. Let $F:A^*\to A^*$ be a morphism fixing a right-infinite word $W$. Suppose that $F$ preserves $\delta$ and that each $F(a)$ has a proper prefix of weight $1$. Then for some $n\geq2$ no $n$th power of a nonempty word occurs in $W$.
\end{lemma}

\begin{proof}
Put $L=\max_{a\in A}|F(a)|$. Every image has at least two letters, since its proper weight-one prefix is nonempty. In the tiling $W=F(W)$ a factor of length $N\ge1$ consists of a block $F(u)$ of complete tiles, possibly empty, and at most two end pieces. If the factor lies strictly inside a tile, count it as one end piece. The end pieces contribute at most $2L$ in absolute value, while $\delta(F(u))=\delta(u)$ and $|u|\le N/2$. The same estimate applies to $u$ in the same tiling. Each repetition at least halves the remaining length, so after at most $1+\lfloor\log_2 N\rfloor$ repetitions nothing remains. Hence a block of length $N$ has net weight at most $2L(1+\lfloor\log_2 N\rfloor)$ in absolute value.

The height inside a block behaves differently. For each letter $a$, $F^j(a)$ has a proper prefix of weight $j$. At $j=0$ the empty prefix suffices. Write $F^j(a)=ubv$ with $\delta(u)=j$ and $b$ the next letter. If $c$ is the chosen proper weight-one prefix of $F(b)$, then $F(u)c$ is a proper prefix of $F^{j+1}(a)$ of weight $j+1$. The level-$j$ tiles of $W=F^j(W)$ have length at most $L^j$. A window of length $2L^j$ contains a whole tile. At a tile boundary the first tile fits, and inside a tile the remaining part leaves room for the next one. The chosen prefix of the whole tile gives a rise of $j$ between two height readings in the window.

Give $A$ the discrete topology. The following cylinders form a basis for the product topology $\mathcal T$ on $A^{\ZZ}$:
\[
 C_m(u)=\{x\in A^{\ZZ}:x_m\cdots x_{m+\ell-1}=u\},
 \qquad m\in\ZZ,\quad u\in A^\ell,\quad \ell\ge1.
\]
Let $X$ consist of the two-sided words whose finite blocks all occur in $W$. We consider the subspace $(X,\mathcal T_X)$, where $\mathcal T_X=\{X\cap U:U\in\mathcal T\}$. The complement of $X$ is the union of the cylinders $C_m(u)$ for which $u$ does not occur in $W$. Thus $X$ is closed in the compact metrisable space $A^{\ZZ}$.

To see that $X$ is nonempty, centre successively longer segments of $W$ at the origin, extend them arbitrarily on the remaining coordinates and take a convergent subsequence. Every finite block of its limit occurs in $W$. Both window estimates therefore hold on $X$. The shift $(Sx)_i=x_{i+1}$ preserves $X$ in both directions and satisfies $S^{-1}(C_m(u)\cap X)=C_{m+1}(u)\cap X$. Hence $S$ is a homeomorphism and $n\cdot x=S^n x$ defines an action of $\ZZ$ on $X$.

Give $X\times\ZZ$ the product topology with $\ZZ$ discrete. To record height, put $f(x)=\delta(x_0)$ and $T(x,k)=(Sx,k+f(x))$. The function $f$ is locally constant, and $T$ is a homeomorphism with inverse $(x,k)\mapsto(S^{-1}x,k-f(S^{-1}x))$.

For either $(E,R)=(X,S)$ or $(E,R)=(X\times\ZZ,T)$, let $\mathscr{Y}(R)=(E\times\RR)/{\sim_R}$ be the suspension obtained by identifying $(y,t+1)$ with $(Ry,t)$. The class $[y,t]$ consists of the points $(R^n y,t-n)$, $n\in\ZZ$. We give $E\times\RR$ the product topology with the usual topology on $\RR$, and $\mathscr{Y}(R)$ the quotient topology. Thus, for $q_R(y,t)=[y,t]$, a set $V\subseteq\mathscr{Y}(R)$ is open iff $q_R^{-1}(V)$ is open in $E\times\RR$. Translation in $t$ induces the suspension flow.

Since the first projection $\pi:X\times\ZZ\to X$ satisfies $\pi\circ T=S\circ\pi$, it induces a continuous map $\tau\colon\mathscr{Y}(T)\to\mathscr{Y}(S)$ between the suspensions (Figure~\ref{fig:lift}).

To see that $\tau$ is a covering, take an open real interval $J$ of length less than one. In the image of $X\times J$ each point has exactly one representative with time in $J$. The preimage is the disjoint union of the images of $X\times\{k\}\times J$. The quotient maps are open because the saturation of an open set is a union of open integer translates. Thus each strip is a chart and projection on each sheet is a homeomorphism onto the base chart. The same charts apply across the gluing. Integer translations of $k$ commute with $T$ and act freely and transitively on every fibre. Thus $\tau$ is a principal $\ZZ$-cover.

For $x\in X$ put $H_0(x)=0$ and $H_n(x)=\sum_{i=0}^{n-1}f(S^i x)$ for $n\ge1$. The lift of $t\mapsto[x,t]$ starting at $[(x,0),0]$ is $t\mapsto[(x,0),t]$. At the $m$th return to the section it has representative $[(S^m x,H_m(x)),0]$.

Suppose now that $x$ has least period $d>0$. Write $H_m=H_m(x)$ and put $D=H_d$. The endpoints of one lifted circuit are $[(x,0),0]$ and $[(x,D),0]$ in the same fibre. Starting at any other integer label translates both endpoints by that integer. The lift closes iff $D=0$ (Figure~\ref{fig:lift}).
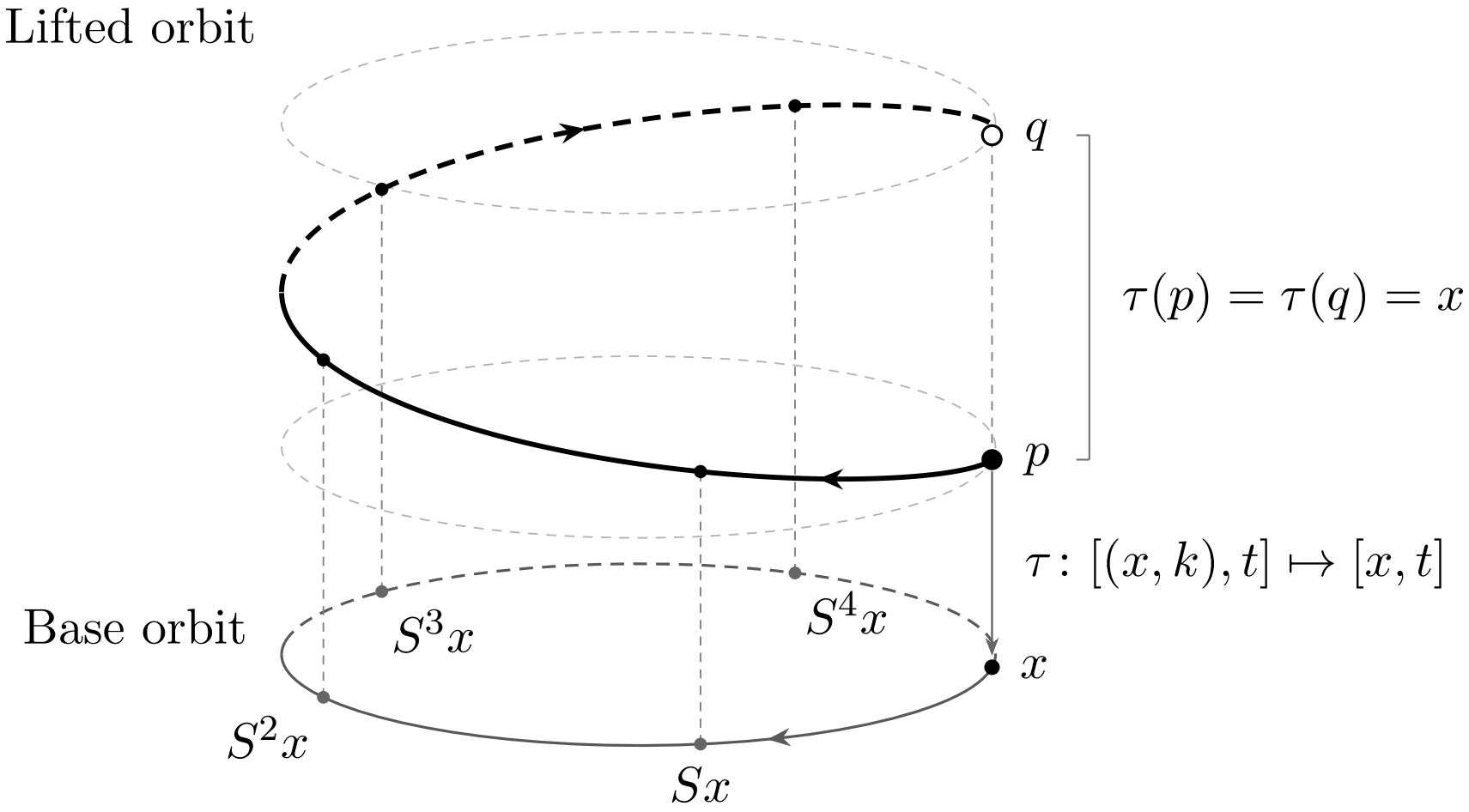
\begin{figure}[H]
\centering
\begin{tikzpicture}[x=1cm,y=1cm,font=\small,
    guide/.style={draw=black!30,line width=.35pt,dash pattern=on 2.2pt off 1.8pt},
    drop/.style={draw=black!50,line width=.35pt,dash pattern=on 2pt off 1.6pt},
    lift/.style={draw=black,line width=1.1pt},
    base/.style={draw=black!65,line width=.6pt},
    pt/.style={circle,fill=black,inner sep=0pt,minimum size=3.4pt},
    bpt/.style={circle,fill=black!60,inner sep=0pt,minimum size=2.8pt},
    flow/.style={postaction={decorate},decoration={markings,
      mark=at position #1 with {\arrow{Stealth[length=5pt,width=4pt]}}}}]
  \def\ra{2.75}\def\rb{0.7}\def\hp{1.6}\def\rise{2.5}\def\tx{-8}
  \def\cut{0.4778}
  \draw[guide] (0,\hp) ellipse[x radius=\ra,y radius=\rb];
  \draw[guide] (0,\hp+\rise) ellipse[x radius=\ra,y radius=\rb];
  \draw[base,flow=.32] ({\ra*cos(\tx)},{\rb*sin(\tx)})
    arc[start angle=\tx,end angle=-180,x radius=\ra,y radius=\rb];
  \draw[base] (-\ra,0) arc[start angle=180,end angle=172,x radius=\ra,y radius=\rb];
  \draw[base,dash pattern=on 3pt off 2pt]
    ({\ra*cos(172)},{\rb*sin(172)})
    arc[start angle=172,end angle=\tx,x radius=\ra,y radius=\rb];
  \foreach \k in {1,...,4}
    \draw[drop] ({\ra*cos(\tx-72*\k)},{\rb*sin(\tx-72*\k)})
      -- ({\ra*cos(\tx-72*\k)},{\hp+\rise*\k/5+\rb*sin(\tx-72*\k)});
  \draw[drop] ({\ra*cos(\tx)},{\hp+\rb*sin(\tx)})
      -- ({\ra*cos(\tx)},{\hp+\rise+\rb*sin(\tx)});
  \draw[lift] plot[domain=0:\cut,samples=90,smooth,variable=\s]
    ({\ra*cos(\tx-360*\s)},{\hp+\rise*\s+\rb*sin(\tx-360*\s)});
  \draw[lift,dash pattern=on 4pt off 2.6pt]
    plot[domain=\cut:1,samples=110,smooth,variable=\s]
    ({\ra*cos(\tx-360*\s)},{\hp+\rise*\s+\rb*sin(\tx-360*\s)});
  \foreach \s in {.14,.7}
    \draw[lift,-{Stealth[length=5.5pt,width=4.5pt]}]
      ({\ra*cos(\tx-360*\s)},{\hp+\rise*\s+\rb*sin(\tx-360*\s)})
      -- ({\ra*cos(\tx-360*(\s+.004))},{\hp+\rise*(\s+.004)+\rb*sin(\tx-360*(\s+.004))});
  \coordinate (x) at ({\ra*cos(\tx)},{\rb*sin(\tx)});
  \coordinate (p) at ({\ra*cos(\tx)},{\hp+\rb*sin(\tx)});
  \coordinate (q) at ({\ra*cos(\tx)},{\hp+\rise+\rb*sin(\tx)});
  \foreach \k in {1,...,4} {
    \node[bpt] (b\k) at ({\ra*cos(\tx-72*\k)},{\rb*sin(\tx-72*\k)}) {};
    \node[pt,minimum size=2.9pt] at ({\ra*cos(\tx-72*\k)},{\hp+\rise*\k/5+\rb*sin(\tx-72*\k)}) {};
  }
  \node[below=1pt] at (b1) {$Sx$};
  \node[anchor=north east,xshift=1pt] at (b2) {$S^2x$};
  \node[anchor=north west,xshift=-2pt] at (b3) {$S^3x$};
  \node[anchor=north west,xshift=-2pt] at (b4) {$S^4x$};
  \draw[black!60,line width=.45pt,-{Stealth[length=4pt,width=3pt]},
        shorten <=2.5pt,shorten >=2.5pt] (p) -- (x)
    node[midway,right=3pt,text=black] {$\tau\colon[(x,k),t]\mapsto[x,t]$};
  \node[pt] at (x) {};
  \node[right=2pt] at (x) {$x$};
  \node[pt,minimum size=4.6pt] at (p) {};
  \node[right=3pt] at (p) {$p$};
  \node[circle,draw=black,fill=white,line width=.6pt,inner sep=0pt,
        minimum size=4.2pt] at (q) {};
  \node[right=3pt] at (q) {$q$};
  \draw[black!55,line width=.4pt]
    ([xshift=.75cm]p) -- ([xshift=.75cm]q)
    ([xshift=.65cm]p) -- ([xshift=.75cm]p)
    ([xshift=.65cm]q) -- ([xshift=.75cm]q);
  \node[right=3pt] at ($([xshift=.75cm]p)!.5!([xshift=.75cm]q)$)
    {$\tau(p)=\tau(q)=x$};
  \node[anchor=east] at (-\ra-.05,\hp+\rise+\rb+.05) {Lifted orbit};
  \node[anchor=east] at (-\ra-.12,.22) {Base orbit};
\end{tikzpicture}
\caption{One circuit lifts from $p=[(x,0),0]$ to $q=[(x,D),0]$. The base labels $S^ix$ omit the interval coordinate $0$ in $[S^ix,0]$. The pale dashed guides indicate alignment and form no part of either orbit. The drawing illustrates the hypothetical case $D\ne0$, which the following estimate excludes for $X$.}
\label{fig:lift}
\end{figure}

After $k$ circuits the displacement is $kD$. The net weight bound on the first $kd$ letters gives
\[
 k|D|=|H_{kd}|\le 2L(1+\lfloor\log_2(kd)\rfloor).
\]
Dividing by $k$ and letting $k$ grow gives $D=0$, so the lift closes. By uniqueness of path lifting, successive circuits repeat the same section heights, so $H_{m+d}=H_m$. Write $H_{\min}$ and $H_{\max}$ for the least and greatest of $H_0,\ldots,H_{d-1}$. Every two section heights differ in absolute value by at most $B=H_{\max}-H_{\min}$.

\Needspace{17\baselineskip}
Choose an integer $j>B$ and take any length-$2L^j$ window $[a,b)$ in the forward word of $x$. Locate an occurrence of this window in $W$. In its level-$j$ tiling, the window contains a whole tile $F^j(e)$. Transfer the tile and its proper prefix back to the corresponding positions in $x$. If the prefix occupies $[s,t)$, then $H_t-H_s=j>B$ (Figure~\ref{fig:height-range}). The whole tile has weight $\delta(e)$ and the whole window has weight $H_b-H_a$.

\begin{figure}[H]
\centering
\begin{tikzpicture}[x=1cm,y=1cm,font=\small,
    heading/.style={anchor=west,font=\small\bfseries,inner sep=0pt},
    guide/.style={draw=black!50,line width=.35pt,densely dotted},
    rule/.style={draw=black!70,line width=.43pt},
    brace/.style={draw=black!85,line width=.5pt,decorate,
      decoration={brace,amplitude=3pt}},
    sample/.style={circle,fill=black,inner sep=0pt,minimum size=2.7pt}]
  \begin{scope}
    \node[heading] at (0,3.24) {Repeating closed lift};
    \draw[rule] (1.36,1.36) -- (1.36,2.22)
      (1.25,1.36) -- (1.46,1.36) (1.25,2.22) -- (1.46,2.22);
    \node[anchor=east] at (1.25,1.36) {$H_{\min}$};
    \node[anchor=east] at (1.25,2.22) {$H_{\max}$};
    \draw[guide] (2.22,1.36) -- (6.63,1.36)
                 (2.22,2.22) -- (6.63,2.22);
    \draw[brace] (1.57,2.22) -- (1.57,1.36)
      node[midway,right=4pt] {$B$};
    \foreach \xx/\yy/\tt in {2.47/1.52/0,3.37/2.04/r,4.37/1.52/d,5.27/2.04/{d+r},6.27/1.52/{2d}}{
      \node[sample] at (\xx,\yy) {};
      \node at (\xx,.87) {$\tt$};
    }
    \node[anchor=west,inner sep=0pt] at (0,-.08) {$H_{d+r}=H_r$ at each phase.};
  \end{scope}
  \begin{scope}[xshift=7.60cm]
    \node[heading] at (0,3.24) {A complete tile in the window};
    \node[sample] at (1.34,1.20) {};
    \node[anchor=east] at (1.24,1.20) {$H_s$};
    \node[sample] at (3.71,2.77) {};
    \node[anchor=west] at (3.80,2.77) {$H_t$};
    \draw[guide] (1.34,1.10) -- (1.34,.73)
                 (3.71,2.68) -- (3.71,.73)
                 (1.45,1.20) -- (2.55,1.20)
                 (2.55,2.77) -- (3.60,2.77);
    \draw[brace] (2.48,1.20) -- (2.48,2.77)
       node[midway,left=4pt] {$j>B$};
    \draw[rule] (.16,.68) -- (6.40,.68) (5.30,.61) -- (5.30,.75);
    \foreach \xx/\tt in {.16/a,1.34/s,3.71/t,6.40/b}
      {\draw[rule] (\xx,.61) -- (\xx,.75);
       \node[anchor=north,inner sep=2pt] at (\xx,.60) {$\tt$};}
    \draw[brace] (5.30,.16) -- (1.34,.16)
      node[midway,below=3pt] {$F^j(e)$};
  \end{scope}
\end{tikzpicture}
\caption{Each dot is an integer height sampled on the time-zero section. A closed lift repeats within a range of width $B$. The proper prefix $[s,t)$ of a complete tile gives the larger rise $j$.}
\label{fig:height-range}
\end{figure}
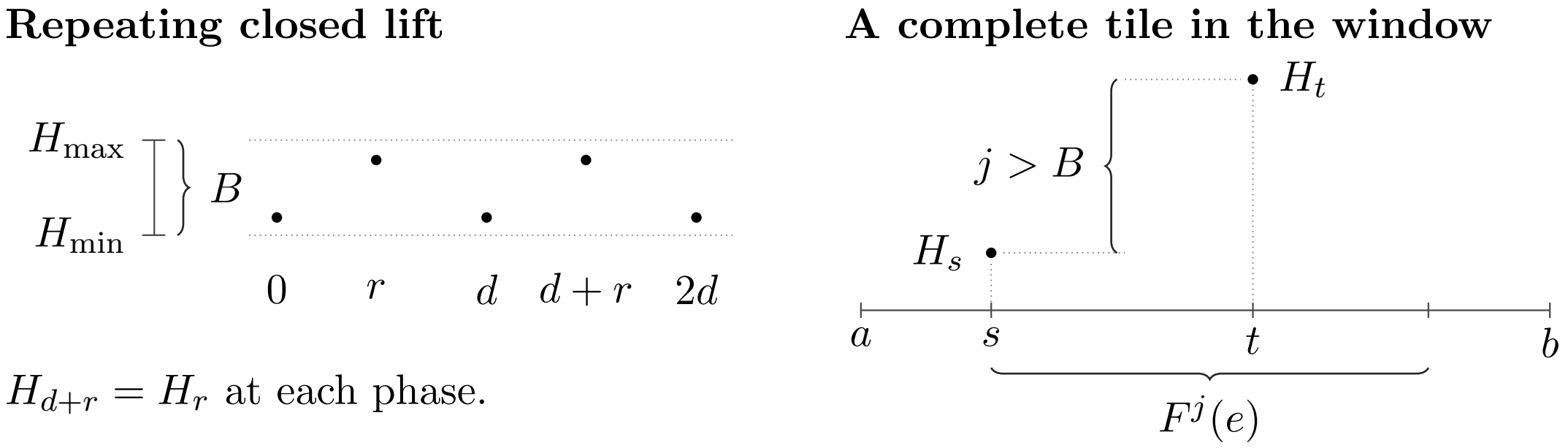

This contradicts the bound $B$. Hence the shift action on $X$ is free.

Let $a$ be the first letter of $W$. Then $F(a)$ begins with $a$ and the iterates $F^j(a)$ are prefixes of $W$ of lengths at least $2^j$. The union of their factor sets is exactly the set of factors of $W$. Consider the D0L system with axiom $a$ and substitution $F$. Its generated words are these iterates.

Suppose that for every $n\ge2$ some nonempty word occurs to the $n$th power as a factor of an iterate. The repetition theorem of Ehrenfeucht and Rozenberg then supplies a single nonempty word $p$ such that, for every $j\ge1$, some iterate contains $p^j$ as a factor \cite[Technical Report, \S3, Theorem~2]{ER}. Every finite block of the two-sided repetition of $p$ lies in one of these powers. That repetition belongs to $X$ and is fixed by $S^{|p|}$, contrary to freeness.
\end{proof}

\begin{corollary}\label{cor:height}
Retain the hypotheses and notation of Lemma~\ref{lem:top} and its proof. The mean drift $H_n/n$ tends uniformly to zero on $X$, yet $f$ is not a continuous coboundary even over $\RR$. The principal $\ZZ$-cover $\tau$ is trivial over the section $X$ but has no continuous section over $\mathscr{Y}(S)$.

For a window of $N$ letters starting at the origin, take all $N+1$ section heights, including both endpoints. Write $H_i=H_i(x)$ and let the greatest rise and fall be
\[
 R_N(x)=\max_{0\le r<s\le N}(H_s-H_r),\qquad
 D_N(x)=\max_{0\le r<s\le N}(H_r-H_s).
\]
For $N\ge 2L$ and $j=\lfloor\log_L(N/2)\rfloor$ we have
\[
 R_N(x)\ge j,\qquad D_N(x)\ge j-1,\qquad
 \max\{R_N(x),D_N(x)\}\le 2L(1+\lfloor\log_2 N\rfloor).
\]
Thus both extrema are $\Theta(\log N)$ uniformly in $x$ and in the starting position, since a window starting at $m\in\ZZ$ is read at $S^m x$.
\end{corollary}
\begin{proof}
Apply the block bound of Lemma~\ref{lem:top} to each subwindow $[r,s)$ of length $s-r\le N$ to obtain the upper estimate. For the first $n$ letters it gives $|H_n(x)|/n\le 2L(1+\lfloor\log_2 n\rfloor)/n$, which tends to zero uniformly in $x$.

Locate the window in $W$. Since $2L^j\le N$, it contains a complete tile $F^j(a)$ in the level-$j$ tiling of $W$. Transfer its start, the end of its chosen proper prefix and the end of the tile to positions $r<s<t$ in $[0,N]$. Then
\[
 H_s-H_r=j,\qquad H_t-H_r=\delta(a),\qquad H_s-H_t=j-\delta(a)\ge j-1.
\]
Both lower bounds use the same intermediate height $H_s$. Only the occurrence in $W$ needs a tiling. For $j\ge2$ the window contains a block of weight zero with an interior rise of at least $j-1$ above its initial height. Since the steps have size at most one, take the last visit to $H_s-(j-1)$ before $s$ and the first visit to that level after $s$ as its endpoints.

For continuous $b:X\to\RR$, measure the height of $(x,k)$ relative to the origin $b(x)$. The new reading $k-b(x)$ gives an integer relabelling iff $b$ is integer-valued. Over $n$ steps the displacement becomes $H_n(x)+b(x)-b(S^n x)$. Thus each displacement changes by at most $2\|b\|_\infty$, preserving both the logarithmic order and the zero mean drift. The increment vanishes iff $f=b\circ S-b$. But then $H_n(x)=b(S^n x)-b(x)$ would be uniformly bounded by compactness of $X$, contrary to the arbitrarily large rises of Lemma~\ref{lem:top}.

Over the section $\{[x,0]:x\in X\}$ the labels already give the product $X\times\ZZ$. An identification over $\mathscr{Y}(S)$ with the product $\mathscr{Y}(S)\times\ZZ$ commuting with integer translations must therefore act on these labels by $k\mapsto k-b(x)$ for some continuous integer-valued $b$. The product flow leaves the integer label fixed. Hence an identification intertwining the flows gives on first return $k+f(x)-b(Sx)=k-b(x)$.

Even a continuous section of $\tau$ would give the same equation. Write its value at $[x,t]$ as $[(x,c(x,t)),t]$. The strip charts make $c$ continuous, so for fixed $x$ its integer value is constant along $0\le t\le1$. Gluing at $[x,1]=[Sx,0]$ gives $c(Sx,0)=c(x,0)+f(x)$. Conversely, an integer-valued continuous solution $b$ gives the section $[x,t]\mapsto[(x,b(x)),t]$ and the product identification $[(x,k),t]\mapsto([x,t],k-b(x))$. The equation makes both maps compatible with the gluing, and adding $b(x)$ gives the inverse identification.
\end{proof}

\section{\texorpdfstring{$\ZZ$}{ℤ}-cover constraints on powers \texorpdfstring{$v^n$}{vⁿ}}

We wrap either the root alone or every node of the original term. With $z$ fresh at each occurrence, put
\[
 \wrapped{M}:=(\lambda z.M)I,\qquad
 \fullywrapped{M}:=
 \begin{cases}
   \wrapped{x} & \text{if } M=x,\\
   \wrapped{(\lambda x.\fullywrapped{P})} & \text{if } M=\lambda x.P,\\
   \wrapped{(\fullywrapped{P}\,\fullywrapped{Q})} & \text{if } M=PQ.
 \end{cases}
\]
Thus $\fullywrapped{(\lambda x.xy)}=\wrapped{(\lambda x.\wrapped{(\wrapped{x}\,\wrapped{y})})}$. Contracting from the leaves up gives $\fullywrapped{M}\bst\wrapped{M}\bto M$, with $\FV(\fullywrapped{M})=\FV(M)$.

Compare the runs just before an original node and at the entrance to its wrapper. The pending closures are paired in stack order, and the environments have corresponding bindings on the free variables of the code. Initially the stacks and environments are empty. At the wrapper the machine pushes $I$ and pops it into the unused binding. The two machines then face corresponding constructors. A push stores corresponding operands, a pop binds corresponding arguments, and a lookup retrieves paired closures. In each case the next comparison again starts at a wrapper entrance. At an empty-stack abstraction or an unbound variable the original run halts immediately and the wrapped run after the two wrapper moves. Thus $w(\fullywrapped{M})=g(w(M))$, where $g$ replaces every address by the wrapper push, the wrapper pop and the underlying constructor at that site. The first two letters have total weight zero.

The second expansion revisits a single occurrence so that each pass contributes the same block of addresses. For the Church numeral $\ulcorner n\urcorner$ with $n\ge1$, take
\[
 G:=\lambda tk.t(\lambda s.k((\lambda u.u)s)),\qquad
 U_n(M):=\ulcorner n\urcorner G(\lambda k.kM)I,
\]
with the gadget binders fresh for $\FV(M)$. Write $J$ for the single occurrence $(\lambda u.u)s$ in $G$, and let $K_0$ be the closure of the final $I$. After the numeral has bound $f$ to the closure of $G$ and its second parameter to the closure of $\lambda k.kM$, its body is entered with just $K_0$ on the stack.

Suppose the remaining numeral body is entered with $K_i$ on the stack. At its next application the machine pushes the remaining subtree and looks up $f$. The two abstractions of this same $G$ bind $t$ to that subtree's closure and $k$ to $K_i$. The body of $G$ pushes a closure $K_{i+1}$ for $\lambda s.kJ$ with $k$ bound to $K_i$. Looking up $t$ enters the remaining subtree with just $K_{i+1}$ on the stack. After $n$ such calls the final numeral variable retrieves $\lambda k.kM$. Its body $kM$ supplies the closure of $M$ to $K_n$.

Call the closure of $M$ at this point $D_0$. Whenever $K_i$ with $i>0$ receives a closure $D$, its abstraction binds $s$ to $D$, and its body $kJ$ passes a closure for $J$ directly to $K_{i-1}$. Descending from $K_n$ through $K_1$ therefore passes to $K_0$ a single closure $D_n$, where each $D_{j+1}$ has code $J$ with $s$ bound directly to $D_j$. The identity $K_0$ pops $D_n$ and looks it up. Its own lookup precedes the repeated block.

At $D_j$ for $j>0$, the application at $J$ pushes its operand closure. The pop at its operator $\lambda u.u$ binds $u$ to that closure. The lookup at the body occurrence of $u$ reaches the operand occurrence of $s$, and its lookup enters $D_{j-1}$ with the stack restored. These are four consecutive visits to the same four syntax sites in every link. Their word $v$ therefore occurs $n$ times consecutively before entry to $M$.

The same run gives the directed reduction $U_n(M)\bst M$. Read back each closure by simultaneously substituting the readbacks of its stored bindings for the corresponding free variables of its code, avoiding capture. For a state, apply the resulting term to the readbacks of the pending closures from top to bottom. A push only decomposes an application, and a lookup exposes the term already substituted at that variable. Both preserve the readback modulo $\alpha$. A pop contracts the application of the current abstraction to the top argument, leaving the remaining applications in place. Thus each pop gives one directed $\beta$-step. The finite prefix above starts at $U_n(M)$ and ends at $D_0$ with empty stack. The only binding in the environment of $D_0$ is that of $k$ to $K_n$, and $k\notin\FV(M)$. Its readback is $M$. Hence $U_n(M)\bst M$, and the defining syntax gives $\FV(U_n(M))=\FV(M)$.

\section{Strict expansions with the same free variables}
\begin{proof}[Proof of Theorem~\ref{thm:main}]
If $M$ cannot reach $\fullywrapped{M}$, take $N=\fullywrapped{M}$. Suppose $M\bst \fullywrapped{M}$. If $M$ halts, its terminal address makes $w(M)$ nonempty, whereas Lemma~\ref{lem:inv} gives $|w(M)|\ge |w(\fullywrapped{M})|=3|w(M)|$.

Thus $W=w(M)$ is infinite. Fix a reduction path $M\bst\fullywrapped{M}$ and let $h$ be its trace morphism. We have
\[
                   W=h(w(\fullywrapped{M}))=h(g(W)).
\]
Thus $F=h\circ g$ fixes $W$ and preserves weights. The image under $h$ of the wrapper push is a proper prefix of $F(e)$ of weight one, since $h$ preserves weights and the wrapper pop and underlying event have nonempty images.

Choose the exponent $n$ excluded by Lemma~\ref{lem:top}. If $M\bst U_n(M)$, fix such a path. Its trace morphism $h'$ would send the factor $v^n$ of its target trace to the factor $h'(v)^n$ of $W$. Since $h'$ is nonerasing, $h'(v)$ is nonempty, contradicting the choice of $n$. Therefore $U_n(M)$ is a strict expansion with the stated free-variable set.
\end{proof}

\end{document}